\documentclass[12pt,oneside,english,a4paper]{amsart}
\usepackage[T1]{fontenc}
\usepackage[utf8]{inputenc}
\usepackage[dvipsnames]{xcolor}
\usepackage[normalem]{ulem}
\usepackage{amsmath,amssymb,amsthm,mathtools,bm}
\usepackage{mathrsfs}
\usepackage{graphicx}
\usepackage{float}
\usepackage[english]{babel}
\usepackage[hmargin=2cm,vmargin=25mm]{geometry}
\usepackage[hidelinks]{hyperref}

\newtheorem{thm}{Theorem}[section]
\newtheorem{lem}[thm]{Lemma}

\newtheorem{prop}[thm]{Proposition}
\theoremstyle{remark}
\newtheorem{rem}[thm]{Remark}

\newcommand{\FFFF}{\mathcal{Q}}
\title{The first absolute moment of alternating sums of partial quotients}
\author{Paolo Minelli}
\address{Institute for Analysis and Number Theory, TU Graz, Kopernikusgasse 24, 8010 Graz, Austria}
\email{minelli@tugraz.at}
\date{}
\begin{document}

\begin{abstract}
We establish an asymptotic formula for the first absolute moment of Dedekind sums. This improves on earlier results of Girstmair and Schoi{\ss}engeier.
\end{abstract}

\maketitle

\section{Introduction}
\subsection{Statement of results}
Let $N \ge 2$, and let $\mathbb{Z}_N^*$ be the set of integers $1 \le a \le N$ with $(a,N)=1$. For each such $a$, the classical Dedekind sum is defined by
\begin{align*}
D\!\left(\frac{a}{N}\right)
:=
\sum_{b=1}^{N-1} \left(\!\!\left(\frac{b}{N}\right)\!\!\right)
\left(\!\!\left(\frac{ba}{N}\right)\!\!\right),
\end{align*}
where $((x)) = x - \lfloor x \rfloor - 1/2$ for $x\notin\mathbb Z$, and $0$ otherwise.

Let now $a/N = [0; a_1, \dots, a_\ell]$ be the continued fraction expansion of $a/N$, with the convention $a_\ell \ge 2$. Define the alternating sum of the partial quotients by
\begin{align*}
S_{\mathrm{alt}}(a/N) := \sum_{j=1}^{\ell} (-1)^j a_j.
\end{align*}
By a theorem of Hickerson and Barkan \cite{Hickerson, Barkan1977}, Dedekind sums are connected with the alternating sum of the partial quotients. More precisely, we have
\begin{align}\label{eq:hickerson-barkan}
D(a/N) = -\frac{1}{12} S_{\mathrm{alt}}(a/N) + O(1),
\end{align}
the constant in the error term being absolute.
The main objective of this paper is to prove an asymptotic for the first (absolute) moment of these sums. More precisely, we prove

\begin{thm}\label{thm:ourresult}
For all sufficiently large $N$,
\begin{align*}
\frac{1}{\varphi(N)} \sum_{a \in \mathbb{Z}_N^*} \left|D\!\left(\frac{a}{N}\right)\right|
=
\frac{1}{2\pi^2} \log^2 N
+
O(\log N \log\log N).
\end{align*}
\end{thm}

This confirms a claim made in \cite{GirstmairSchoissengeier2005}.

\subsection{Previous work and contextualization}

These sums appeared for the first time in Dedekind's investigation of the transformation of the $\eta$ function under linear fractional transformations (see e.g.,~\cite{Dedekind1930}).
The Dedekind eta function is given by
\[
\eta(\tau) \;=\; e^{\pi i \tau/12}
  \prod_{n=1}^{\infty}\bigl(1 - e^{2\pi i n\tau}\bigr),
  \qquad \tau \in \mathbb{H}.
\]
Under the action of a linear fractional transformation given by an element
$A= \bigl(\begin{smallmatrix} a & b \\ c & d \end{smallmatrix}\bigr)
\in \mathrm{SL}_2(\mathbb{Z})$ with $c > 0$, the $\eta$ function transforms (see e.g.,~\cite[Chapter 3]{Apostol1990}) as
\[
\eta\!\left(A\tau\right)
  \;=\; \varepsilon(a,b,c,d)\cdot(-i(c\tau+d))^{1/2}\cdot\eta(\tau),
\]
where the multiplier is given by
\[
\varepsilon(a,b,c,d)
  \;=\; \exp\!\left(\pi i\left(\frac{a+d}{12c} - D(d/c)\right)\right),
\]
extending $D(x)$ to $\mathbb{Q}$ by $1$-periodicity.
These sums have been extensively studied. For instance, Hickerson \cite{Hickerson} showed that the set $\{D(h/k): h/k\in \mathbb{Q}\}$ is dense in the real line, and the set $\{(h/k, D(h/k)): h/k\in \mathbb{Q}\}$ is dense in the plane.
Vardi \cite{Vardi1987}, exploiting a connection between Dedekind sums and Kloosterman sums, showed that for any real $r>0$, the set
\[
\{ rD(h/k) \bmod 1: 0<h<k\leq X \text{ with } \gcd(h,k)=1\}
\]
equidistributes in $[0,1)$ as $X\to\infty$. In addition, Vardi \cite{Vardi1993} showed that, under an extra average over the denominator, the normalized sums $D(a/N)/\log N$ converge to a Cauchy law. More precisely, setting
\[
\FFFF(X):=\left\{\frac{a}{N}: a\in \mathbb{Z}_N^*, \ 2\leq N\leq X\right\},
\]
we have
\begin{align*}
    \frac{\#\left\{ \frac{a}{N}\in \FFFF(X): \frac{D(a/N)}{\log N} \le \frac{u}{2\pi} \right\}}{\#\FFFF(X)}
    \longrightarrow
    \frac{1}{\pi}\int_{-\infty}^{u} \frac{1}{1+y^2} \,dy
\end{align*}
as $X \to \infty$.
In very recent days, a fixed-denominator version of the above has been established by El-Baz, Str\"ombergsson, and Wu~\cite{elbaz2026cauchydistributionfixeddenominatordedekind}.
The reader seeking further information on Dedekind sums and related results is referred to the monograph \cite{RademacherGrosswald1972} and to the survey article of Girstmair \cite{Girstmair2018}.

\subsection{Moments of Dedekind sums}
For a fixed integer $m \ge 1$ and denominator $N$, Conrey et al.~\cite{ConreyEtAl1996} gave asymptotics for all even moments of Dedekind sums
\begin{align}\label{eq:Conrey}
\mathscr{M}_{2m}(N):=\sum_{\substack{1\leq a\leq N \\ (a,N)=1}}
\left|D\!\left(\frac{a}{N}\right)\right|^{2m}
\sim C_m(N) N^{2m},
\end{align}
where the leading constant $C_m(N)$ is given explicitly by
\[
C_m(N) :=
\begin{cases}
\displaystyle \frac{2}{12^{2m}} \frac{\zeta(2m)^2}{\zeta(4m)}, & \text{if } N \text{ is prime}, \\[10pt]
\displaystyle \frac{f_m(N)}{12^{2m}}, & \text{if } N \text{ is composite},
\end{cases}
\]
and $f_m$ is the arithmetic function defined via the Dirichlet series
\[
\sum_{k=1}^{\infty} \frac{f_m(k)}{k^s}
=
2\frac{\zeta(2m)^2}{\zeta(4m)} \frac{\zeta(s+4m-1)}{\zeta(s+2m)^2}\zeta(s).
\]
This result has since attracted attention from several authors. See e.g.,~\cite{Zhang1996} for improvements on the error term,~\cite{BordaMunschShparlinski2024} for results on correlations and moments over small multiplicative subgroups, and~\cite[Theorem 3]{Bettin2019} for further generalizations. 
For fixed denominator $N$, Girstmair and Schoi{\ss}engeier \cite{GirstmairSchoissengeier2005} studied the first absolute moment of Dedekind sums, proving the following lower bound for all sufficiently large $N$
\begin{align}\label{eq:GirSchobound}
\frac{1}{\varphi(N)} \sum_{\substack{1 \le a \le N \\ (a,N)=1}} |D(a/N)|
\ge
\frac{1}{4\pi^2} \log^2 N,
\end{align}
and speculated on the existence of an asymptotic of the shape
\begin{align*}
\frac{1}{\varphi(N)} \sum_{\substack{1 \le a \le N \\ (a,N)=1}} |D(a/N)|
\sim
\frac{1}{2\pi^2} \log^2 N,
\end{align*}
see \cite[p.~191]{GirstmairSchoissengeier2005}. Theorem~\ref{thm:ourresult} confirms this expectation.

\subsection{Structure of the paper}
This paper is structured as follows. In the next section, we briefly discuss the relevant background and the method used by Conrey et al.~\cite{ConreyEtAl1996} and also applied, \textit{mutatis mutandis}, by Girstmair and Schoi{\ss}engeier \cite{GirstmairSchoissengeier2005} to obtain \eqref{eq:GirSchobound}. We then describe our strategy in Section~3 and recall the relevant machinery from \cite{AistleitnerBordaHauke2024} (together with Shiu's theorem) in Section~4. The key lemmas needed for the proof of Theorem~\ref{thm:ourresult} are collected in Section~\ref{sec:keylemmas}.

\section{Background on continued fractions and earlier methods}
From the Hickerson-Barkan identity \eqref{eq:hickerson-barkan}, one extracts an upper bound for the normalized first absolute moment:
\begin{align}\label{eq:trivialbound-hickerson-heilbronn}
    \frac{1}{\varphi(N)}
    \sum_{\substack{1 \le a \le N \\ (a,N)=1}}
    |D(a/N)|
    \le
    \frac{1}{12\varphi(N)}
    \sum_{\substack{1 \le a \le N \\ (a,N)=1}}
    S(a/N)
    + O(1),
\end{align}
where
\begin{align}\label{eq:SaNsum}
S(a/N) := \sum_{j=1}^{\ell(a/N)} a_j
\end{align}
is the sum of the partial quotients in the continued fraction expansion of $a/N$. The quantity in \eqref{eq:SaNsum} is a well-studied object. Indeed, by a theorem of Liehl \cite[Satz~1]{Liehl1983} (see also \cite{Panov1982a, YaoKnuth1975}), one has the asymptotic
\begin{align}\label{eq:Sansumaverage}
\frac{1}{\varphi(N)}
\sum_{\substack{1 \le a \le N \\ (a,N)=1}} S(a/N)
=
\frac{6}{\pi^2} \log^2 N + O(\log N),
\end{align}
from which one immediately infers the upper bound
\begin{align*}
    \frac{1}{\varphi(N)}
    \sum_{\substack{1 \le a \le N \\ (a,N)=1}} |D(a/N)|
    \leq
    \frac{1}{2\pi^2} \log^2 N
    +
    O(\log N).
\end{align*}
Concerning \eqref{eq:Sansumaverage}, it should be pointed out that the mean is not a fair representation of the typical size of the sum $S(a/N)$. Indeed, the asymptotic in \eqref{eq:Sansumaverage} is dominated by sporadically large values, that is, $a \bmod N$ with very large partial quotients $a_i$. The typical value is of size $(12/\pi^2) \log N \log\log N$. More precisely, we have the following result of Aistleitner, Borda, and Hauke \cite[Theorem 1]{AistleitnerBordaHauke2024}.

\begin{thm}\label{thm:AistleitnerBordaHauke2024concentration}
Let $C>0$ be arbitrary. For all $N \geq 3$ and $0 < t \leq (\log N)^C$, we have
\[
\frac{1}{\varphi(N)}
\left\vert
\left\{
a \in \mathbb{Z}_N^* : 
\left\vert
S\!\left(\frac{a}{N}\right) - \frac{12}{\pi^2} \log N \log\log N
\right\vert
\geq t \log N
\right\}
\right\vert
\ll \frac{1}{t},
\]
with an implied constant depending only on $C$.
\end{thm}

In view of the result above, it is natural to expect that the moments of the alternating sums (and hence of Dedekind sums) are governed by the sporadic values $a \bmod N$ with some large partial quotients. This heuristic is exactly the guiding principle behind the bounds \eqref{eq:Conrey} and \eqref{eq:GirSchobound}.

\subsection{Higher moments revisited, and limitations of that method}
For simplicity, let us assume throughout this subsection, that $N$ is prime. In this subsection we will sketch how the sporadic large values dictate the main term in the asymptotic. We start by revisiting the argument in \cite{GirstmairSchoissengeier2005, ConreyEtAl1996}. The idea is that the main contribution to the higher moments (and also to the first absolute moment) originates from $a/N$ with a single huge partial quotient. Writing $a/N = [0; a_1, \dots, a_\ell]$, assume $\ell$ is sufficiently large and that $j \in \{1, \dots, \ell-1\}$. Then we have
\begin{align}
    |D(a/N)| \approx \frac{1}{12} \left| a_1 - a_2 + \cdots \pm a_{j+1} \mp \cdots + (-1)^{\ell-1} a_\ell \right|.
\end{align}
If $a_{j+1}$ is much larger than $\sum_{\substack{i \le \ell \\ i \ne j+1}} a_i$, then we expect $D(a/N) \approx (-1)^j a_{j+1}/12$. This heuristic is made precise in \cite{ConreyEtAl1996} via the following lemma.

\begin{lem}[{\cite[Lemma~2]{ConreyEtAl1996}}]\label{lem:conrey}
Suppose that $N \geq 1$ and that $1 \leq a \leq N$ with $(a,N)=1$. Suppose that $1 \leq k \leq N$ with $(k,N)=1$, and that $b \in \mathbb{Z}$ satisfies $(b,k)=1$. Define $\varepsilon = a k - b N$. Then
\[
D(a/N) = \frac{N}{12k \varepsilon} + O\!\left( |D(b/k)| + |\varepsilon| \right).
\]
For $\varepsilon = 0$, the main term should be interpreted as $0$.
\end{lem}

The idea in \cite{GirstmairSchoissengeier2005, ConreyEtAl1996} is to fix all possible prefixes $b/k$ for $k \le K$, and then select only those $a \bmod N$ sitting in some cylinder with prefix $b/k$ and $(j+1)$-st digit $a_{j+1}$ large. More precisely, and focusing specifically on \cite{GirstmairSchoissengeier2005}, Girstmair and Schoi{\ss}engeier defined (see \cite[p.~190, Equation~(2) for $N$ prime]{GirstmairSchoissengeier2005}) $K = \sqrt{N}/\log N$ and took
\begin{align*}
\mathcal{F}(N) &:= \bigcup_{k \le K} \bigcup_{\substack{1 \le b \le k \\ (b,k)=1}} 
\left\{ a \bmod N : (a,N)=1,\ \left| \frac{a}{N} - \frac{b}{k} \right| \le \frac{1}{k \sqrt{N} \log N} \right\}.
\end{align*}
Thus, the fractions $a/N$ are those lying in a thin interval of radius $1/(k \sqrt{N} \log N)$ around the prefix $b/k$. This forces the next partial quotient $a_{j+1}$ to be large.

Notice that for any $a \in \mathcal{F}(N)$ belonging to the arc around $b/k$ with $k \le K = \sqrt{N}/\log N$, the defining condition implies
\begin{align*}
    \left|\frac{a}{N} - \frac{b}{k}\right|
    \le
    \frac{1}{k\sqrt{N}\log N}
    \le
    \frac{1}{k^2 (\log N)^2}.
\end{align*}
By Legendre's theorem on continued fractions, for all sufficiently large $N$, $b/k$ is automatically a convergent $p_j/q_j = [0; a_1, \dots, a_j]$ of $a/N = [0; a_1, \dots, a_\ell]$ for some $0 \le j < \ell$ (with $p_j = b$, $q_j = k$, and the standard convention $p_{-1}=1, q_{-1}=0, p_0=0, q_0=1$). Write the $(j+1)$-st complete quotient in lowest terms as
\begin{align*}
    \alpha_{j+1}
    :=
    [a_{j+1}; a_{j+2}, \dots, a_\ell]
    =
    a_{j+1} + [0; a_{j+2}, \dots, a_\ell]
    =:
    \frac{r_2}{r_1},
\end{align*}
so that $r_1 \ge 1$ is the denominator of the remaining tail $t/r_1 := [0; a_{j+2}, \dots, a_\ell]$ (with $t=0, r_1=1$ if $j=\ell-1$). From the standard convergent identities
\begin{align*}
    a = p_j r_2 + p_{j-1} r_1,
    \qquad
    N = q_j r_2 + q_{j-1} r_1,
    \qquad
    p_{j-1} q_j - p_j q_{j-1} = (-1)^j,
\end{align*}
we obtain
\begin{align*}
    \varepsilon := a k - b N = (-1)^j r_1
    \qquad\text{and}\qquad
    \frac{N}{k \varepsilon}
    =
    (-1)^j \left(\alpha_{j+1} + \frac{q_{j-1}}{q_j}\right)
    =
    (-1)^j a_{j+1} + O(1).
\end{align*}
In particular, $|\varepsilon| = r_1$ is the denominator of the tail $[0; a_{j+2}, \dots, a_\ell]$, and Lemma~\ref{lem:conrey} becomes immediate from the Hickerson-Barkan formula:
\begin{align*}
    12 D\!\left(\frac{a}{N}\right)
    &=
    12 D\!\left(\frac{b}{k}\right)
    + (-1)^j a_{j+1}
    + (-1)^{j+1}\,12 D\!\left(\frac{t}{|\varepsilon|}\right)
    + O(1) \\
    &=
    \frac{N}{k\varepsilon}
    + O\bigl(|D(b/k)| + |\varepsilon|\bigr).
\end{align*}

Since $N$ is prime, each pair $(k, b)$ with $1 \le k \le K$, $0 \le b \le k-1$, $(b,k)=1$ and each residue $\varepsilon \equiv -bN \pmod{k}$ with $1 \le |\varepsilon| \le K$ uniquely determines $a \equiv (bN + \varepsilon)/k \pmod{N}$ with $a \in \mathbb{Z}_N^*$. Using the continued-fraction identification $\frac{N}{k|\varepsilon|} = a_{j+1} + O(1)$ with prefix denominator $q_j = k \le K$ and tail denominator $r_1(j) = |\varepsilon| \le K$, for $p \in \{1, 2, 4, 6, \dots\}$ the main contribution in \eqref{eq:GirSchobound} (when $p = 1$) and \eqref{eq:Conrey} (when $p \ge 2$ is even) arises from
\begin{align*}
    \sum_{k \le K}
    \sum_{\substack{1 \le b \le k \\ (b,k)=1}}
    \sum_{\substack{1 \le |\varepsilon| \le K \\ \varepsilon \equiv -bN \pmod{k}}}
    \left(\frac{N}{k|\varepsilon|}\right)^{p}
    \;=\;
    \sum_{a \in \mathcal{F}(N)}
    \sum_{\substack{0 \le j < \ell(a/N) \\ q_j \le K,\ r_1(j) \le K}}
    \bigl(a_{j+1}(a/N) + O(1)\bigr)^{p}.
\end{align*}

For higher moments~\cite{ConreyEtAl1996} ($p \ge 2$ even), the main contribution arises solely from the ``monster'' coefficients $a_{j+1} \asymp N$ (corresponding to $k|\varepsilon| \ll 1$). Indeed, the sum over $k$ and $\varepsilon$ of $(k|\varepsilon|)^{-p}$ converges (so the range $k, |\varepsilon| \le K$ already captures the full main term), and clearly at most one such coefficient can appear in the expansion of $a/N$. By contrast, for the first moment in~\cite{GirstmairSchoissengeier2005} ($p = 1$), one is forced to keep both $k$ and $|\varepsilon|$ below $K \le \sqrt{N}$ to ensure that the arcs remain disjoint and that the contribution of $a_{j+1}$ is not dominated by other terms in the expansion. However, this comes at the price of the $1/2$ factor in the asymptotics, as -roughly speaking- doing so, one ignores the contribution of all large partial quotients $a_{j+1}$ landing in the second half of the expansion, where $q_j \gg \sqrt{N}$.

\section{Outline of the proof}

Girstmair and Schoi{\ss}engeier's earlier approach isolated the contribution of fractions possessing a single unusually large partial quotient. As they remarked (see \cite[p.~191]{GirstmairSchoissengeier2005}):
\begin{quote}
    \itshape
    [...] So this upper bound is in some sense trivial since it is just based on the estimate
    \begin{align*}
        \left| a_1 - a_2 \pm \dots \pm a_\ell \right| \leq \sum_{j=1}^{\ell} a_j.
    \end{align*}
    Nevertheless, numerical computations suggest that the bound in (2.1) is sharp. [...] Apparently the sign changes in $a_1 - a_2 \pm \dots \pm a_\ell$ have no influence on the main term of the asymptotics, but only on the error term.
    \par
    \hfill
\end{quote}

As we saw in the preceding section, what obstructs the Farey-arc argument is the fact that Lemma~\ref{lem:conrey} can detect the occurrence of a single large partial quotient, but it cannot verify that it is the unique one appearing in the continued fraction expansion. If, for example, two coefficients of roughly the same size appear, they could either add up with the same sign or fall at positions of opposite parity, canceling each other out. Our plan is to show that these cases bring only a negligible contribution.

\subsection*{Toy heuristic}

Before continuing, we present a simple heuristic model that shows the motivation behind the proof. We stress that this is just a conceptual toy model and not a rigorous argument.

Let $\ell \asymp \log N$ and let $X_1, \dots, X_\ell$ be i.i.d.\ positive integer-valued random variables with
\begin{align*}
    \mathbb{P}(X_i = m) = \frac{C}{m^2} \qquad (m \ge 1),
\end{align*}
where $C := 6/\pi^2$, so that $\mathbb{P}(X_i > T) = C/T + O(T^{-2})$ and $\mathbb{P}(X_i \in [L, 2L]) \asymp L^{-1}$. Fix a scale $L \in [H, N]$ (with $H$ large, say $H = (\log N)^{2026}$) and declare a variable ``small'' if $X_i \le (\log N)^2$. Since $\ell \approx \log N$, the probability that $\ell - 1$ independent variables are all small is
\begin{align*}
    \mathbb{P}\bigl(X_1 \le (\log N)^2\bigr)^{\ell - 1}
    = \left(1 - O\!\left(\frac{1}{(\log N)^2}\right)\right)^{\ell - 1}
    = 1 + o(1).
\end{align*}
Define the event that we have a \emph{``king''}, that is, a single coefficient that dominates all others:
\begin{align*}
    E_{\mathrm{king}}(L) := \bigl\{\exists!\, j \in \{1, \dots, \ell\} : X_j \in [L, 2L],\text{ and } X_i \le (\log N)^2 \text{ for all } i \neq j\bigr\}.
\end{align*}
By independence,
\begin{align*}
    \mathbb{P}\bigl(E_{\mathrm{king}}(L)\bigr)
    = \ell\,\mathbb{P}(X_1 \in [L, 2L])\,\mathbb{P}\bigl(X_1 \le (\log N)^2\bigr)^{\ell - 1}
    \asymp \frac{\log N}{L}.
\end{align*}
On $E_{\mathrm{king}}(L)$, the remaining $\ell - 1$ terms sum to at most $\ell (\log N)^2 \ll (\log N)^3$, so
\begin{align*}
    \left|\sum_{i=1}^\ell (-1)^i X_i\right| \sim X_j \asymp L.
\end{align*}
Thus, scale $L$ contributes $\asymp L \cdot (\log N)/L = \log N$, and summing over the $\asymp \log N$ dyadic scales $L \in [H, N]$ gives the main term $\asymp (\log N)^2$.

By contrast, for the event $E_{\mathrm{lords}}^{(2)}(L)$ that we have a \emph{diarchy} (say, two ``lords''), where exactly two variables satisfy $X_{j_1}, X_{j_2} \in [L, 2L]$ (with $L \ge H$) and all others are $\le (\log N)^2$, independence gives
\begin{align*}
    \mathbb{P}\bigl(E_{\mathrm{lords}}^{(2)}(L)\bigr)
    \le \binom{\ell}{2}\,\mathbb{P}(X_1 \in [L, 2L])^2
    \asymp \frac{(\log N)^2}{L^2}.
\end{align*}
Summing $L \cdot \mathbb{P}\bigl(E_{\mathrm{lords}}^{(2)}(L)\bigr) \ll (\log N)^2/L$ over dyadic $L \ge H$ gives only $\ll (\log N)^2/H$, and similarly, $n \ge 3$ lords contribute even less.

\subsection{Sketch of the proof}

\noindent Let us introduce the threshold
\begin{align*}
H := (\log N)^{2026}.
\end{align*}
The decomposition below is taken with respect to $H$. For $a \in \mathbb{Z}_N^*$, let
\begin{align*}
A_1(a) \ge A_2(a) \ge \cdots \ge A_\ell(a)
\end{align*}
be an ordering of the partial quotients $a_1, \dots, a_\ell$ in non-increasing order, and set
\begin{align*}
\Omega_{\mathrm{plebe}}
:=
\bigl\{a \in \mathbb{Z}_N^* : A_1(a) < H\bigr\}.
\end{align*}
Let $R := \log N\,f(N)$, where $f$ is a monotonically increasing function with $1 \le f(N) \le \log N$ and $f(N) \to \infty$ as $N \to \infty$ (ultimately we will set $f(N) = \log N$). Define the ``king'' set by
\begin{align*}
\Omega_{\mathrm{king}}
:=
\left\{
a \in \mathbb{Z}_N^* :
A_1(a) \ge H,\quad
A_2(a) \le \frac{A_1(a)}{R}
\right\},
\end{align*}
and, for $n \ge 2$, the $n$-lord set by
\begin{align*}
\Omega_{\mathrm{lords}}^{(n)}
:=
\left\{
a \in \mathbb{Z}_N^* :
A_1(a) \ge H,\quad
A_j(a) > \frac{A_1(a)}{R}\ \ (1 \le j \le n),\quad
A_{n+1}(a) \le \frac{A_1(a)}{R}
\right\}.
\end{align*}
Setting $\Omega_{\mathrm{lords}} := \bigcup_{n \ge 2} \Omega_{\mathrm{lords}}^{(n)}$, we obtain the partition
\begin{align*}
\mathbb{Z}_N^*
=
\Omega_{\mathrm{plebe}}
\;\sqcup\;
\Omega_{\mathrm{king}}
\;\sqcup\;
\Omega_{\mathrm{lords}}.
\end{align*}
For $a \in \Omega_{\mathrm{lords}}^{(n)}$ (or $a \in \Omega_{\mathrm{king}}$ with $n=1$), write
\begin{align*}
T_n(a) := \sum_{i=1}^{n} A_i(a).
\end{align*}
Since $\ell(a/N) \ll \log N$ and $A_j(a) \le A_1(a)/R$ for all $j \ge n+1$, the tail satisfies
\begin{align*}
\sum_{j=n+1}^{\ell} A_j(a)
\ll
\frac{\log N}{R} A_1(a)
=
\frac{A_1(a)}{f(N)}
\le
\frac{T_n(a)}{f(N)},
\end{align*}
so that
\begin{align*}
S(a/N) = T_n(a)\bigl(1 + O(1/f(N))\bigr).
\end{align*}
In particular, on $\Omega_{\mathrm{king}}$ (\emph{nomen omen}), the single largest partial quotient dominates the entire sum, and
\begin{align}\label{eq:dedekind for kings}
|S_{\mathrm{alt}}(a/N)|
=
A_1(a)\bigl(1 + O(1/f(N))\bigr)
=
S(a/N)\bigl(1 + O(1/f(N))\bigr).
\end{align}
Thus, on $\Omega_{\mathrm{king}}$, the contribution of all partial quotients other than $A_1(a)$ is negligible, and we obtain
\begin{align*}
    \frac{1}{\varphi(N)}
    \sum_{a \in \Omega_{\mathrm{king}}}
    \left|S_{\mathrm{alt}}\!\left(\frac{a}{N}\right)\right|
    &=
    \frac{1}{\varphi(N)}
    \sum_{a \in \Omega_{\mathrm{king}}} A_1(a)
    +
    O\!\left(\frac{\log^2 N}{f(N)}\right) \\
    &=
    \frac{1}{\varphi(N)}
    \sum_{a \in \Omega_{\mathrm{king}}} S\!\left(\frac{a}{N}\right)
    +
    O\!\left(\frac{\log^2 N}{f(N)}\right).
\end{align*}

\noindent Thus, the proof reduces to the following two facts:
\begin{enumerate}
    \item The total contribution coming from the plebe $a \in \Omega_{\mathrm{plebe}}$ is negligible:
    \begin{align*}
        \frac{1}{\varphi(N)}
        \sum_{a \in \Omega_{\mathrm{plebe}}} S\!\left(\frac{a}{N}\right)
        \ll \log N \log\log N.
    \end{align*}
    \item The total contribution of the sum of partial quotients over the lords $a \in \Omega_{\mathrm{lords}}$ is negligible:
    \begin{align*}
        \frac{1}{\varphi(N)}
        \sum_{a \in \Omega_{\mathrm{lords}}} S\!\left(\frac{a}{N}\right)
        = o(1).
    \end{align*}
\end{enumerate}

For a technical reason that will become clear shortly, we treat the case of $n \ge 3$ lords separately from that of the ``diarchies'', i.e., $n = 2$. More precisely, in the case where one has at least three lords, one can exploit the fact that to collect statistics for the partial quotients of a fraction $a/N$ of length $\ell$, one essentially needs to travel only halfway, up to $\ell/2$. The presence of three terms allows us to quantitatively exploit their scarcity (which is forced by the existence of the large coefficients) via Markov's inequality. This trick no longer works in the case of a diarchy, i.e., only two lords. To remedy this, we adopt a direct counting argument, refining that of Liehl~\cite{Liehl1983}, which allows us to reduce the problem to (essentially) weighted sums of the divisor function in arithmetic progressions. We remark that the counting argument of Section~6 can in fact be adapted to cover all $n \ge 2$ simultaneously. We nevertheless include the elementary and Shiu-free reflection argument for $n \ge 3$ in Section~5.2, as it may be useful in other settings where divisor-sum reductions are unavailable.

\subsection{Human-AI contribution split}

The idea of reducing the problem to controlling the occurrence of the lords $\Omega_{\mathrm{lords}}$, and its execution using ideas from Aistleitner, Borda, and Hauke~\cite{AistleitnerBordaHauke2024} (for $n \ge 3$) and Liehl~\cite{Liehl1983} (for the diarchic case), are due to the author. The author obtained the current result for prime $N$ or (trading off something in the error term) for any $N$ with $N/\varphi(N)=o(\log\log N)$.

Indeed, we initially estimated the quantity $|\Omega_{\mathrm{lords}}^{(2)}(X_1,X_2)|$ in Lemma~\ref{lem:two-lords-dyadic} trivially, as in the $X_1X_2 > W^3$ case. Unfortunately, for $N/\varphi(N) \gg \log\log N$ this is problematic: when we bound the contribution from the plebe $\Omega_{\mathrm{plebe}}$, if $H$ is taken to be $W^3$ instead of $(\log N)^{2026}$, then a direct application of the bound from \cite[Theorem~12]{AistleitnerBordaHauke2024} fails due to the presence (actually only apparent; see below) of the $\log\log N$ factor. Noticing the structure of the problem (multiplicative function in arithmetic progressions), we consulted large language models (Neon and DeepSeek) to draw an appropriate Brun-Titchmarsh result from the literature and give a short solution. This led to the current bound in Lemma~\ref{lem:two-lords-dyadic}. The appeal to Shiu's theorem is not really crucial, as it is possible to remove the $\log\log N$ factor in \cite[Theorem~12]{AistleitnerBordaHauke2024}, at least for the scale $\theta_2 \sim W$, by fine-tuning the selection of parameters when applying the fundamental lemma of sieve theory (see \cite[Sections~II-IV]{AistleitnerBordaHauke2024}). However, it seems that this leads to an error term of inferior quality. These models were also used for editing and polishing the manuscript as well as generating the Python code for the figure here.

\subsection*{Acknowledgements}
We thank Christoph Aistleitner, Marc Technau, Hannah Porath, Daniel El-Baz, Matteo Bordignon, Yutong Song, and Noy Soffer-Aranov for comments on an earlier version of this draft. For open access purposes, the author has applied a CC BY public copyright license to any author accepted manuscript version arising from this submission.

\section{Preparatory section}

In this section, we list some basic facts about continued fractions and we import the machinery from \cite{AistleitnerBordaHauke2024} that is relevant to our proof. Let $b/k$ be a reduced fraction with continued fraction expansion $b/k = [0; b_1, \dots, b_s]$.

\begin{figure}[H]
    \centering
    \includegraphics[width=0.95\linewidth]{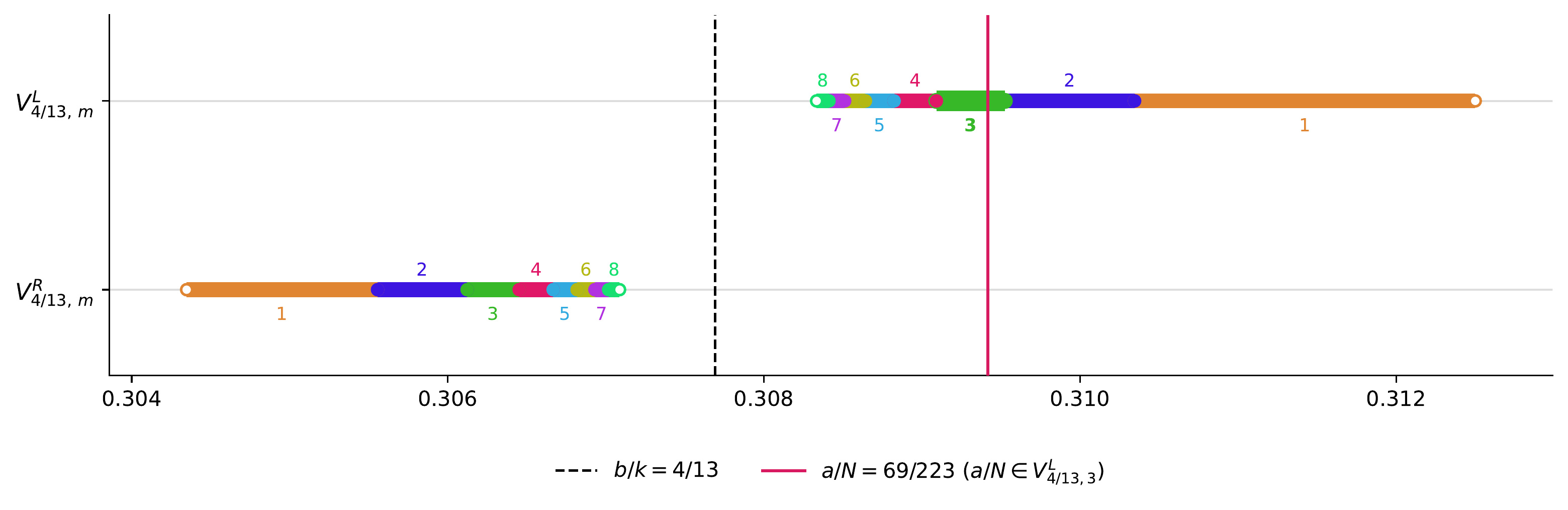}
    \caption{The cylinder intervals $V^L_{b/k,m}$ and $V^R_{b/k,m}$ for the convergent $b/k = 4/13 = [0;3,4]$ with $m$ in the range $[1,8]$. Taking $a/N = 69/223 = [0;3,4,3,5]$, we see clearly that $a/N$ sits inside $V^L_{4/13,3}$, because its next partial quotient after $[0;3,4]$ is $3$.}
    \label{fig:V-regions}
\end{figure}

For any real $1 \le \theta_1 \le \theta_2$ and any non-decreasing function $f : \mathbb{N} \to [0,\infty)$, define the truncated partial-quotient sum
\begin{align}\label{eq:f-statistic}
    S_{f,\theta_1,\theta_2}\!\left(\frac{a}{N}\right)
    :=
    \sum_{i=1}^{\ell} \mathbf{1}_{\{\theta_1 \le a_i \le \theta_2\}} f(a_i).
\end{align}
Given any integers $k \ge 1$, $b \in \mathbb{Z}_k^*$, and $m \ge 1$, we define intervals $V^L_{b/k,m}$ and $V^R_{b/k,m}$ as follows. (See Figure~\ref{fig:V-regions}.) Assume first that $k \ge 2$, and consider the continued fraction expansion $b/k=[0;b_1,b_2,\ldots, b_s]$ with $b_s>1$. Associated with this expansion is the map $h_{b_i}(x) = 1/(b_i + x)$; the composition of these maps gives a continued fraction transformation. Indeed, for $x \in [0,1]$,
\begin{align*}
    h_{b_1} \circ h_{b_2} \circ \cdots \circ h_{b_s}(x)
    =
    \cfrac{1}{b_1 + \cfrac{1}{b_2 + \cfrac{1}{\ddots + \cfrac{1}{b_s + x}}}}.
\end{align*}
The image of the unit interval under this map is an interval whose endpoints are obtained by taking $x=0$ and $x=1$, giving the continued fractions $[0;b_1,\dots,b_s]$ and $[0;b_1,\dots,b_s,1]$. More precisely, the intervals $V^L_{b/k,m}$ and $V^R_{b/k,m}$ are defined via such images with an extra partial quotient $m$ inserted, as follows.

For $m \ge 1$, set $I_m := [0,1)$ if $m > 1$ and $I_1 := (0,1)$, and let
\begin{align*}
    V^L_{b/k,m} = h_{b_1} \circ \cdots \circ h_{b_s} \circ h_m(I_m),
\end{align*}
that is, the interval with endpoints $[0;b_1,b_2,\ldots, b_s,m]$ (included if and only if $m>1$) and $[0;b_1,b_2,\ldots, b_s, m+1]$ (not included). Similarly, let
\begin{align*}
    V^R_{b/k,m} = h_{b_1} \circ \cdots \circ h_{b_{s-1}} \circ h_{b_s-1} \circ h_1 \circ h_m(I_m),
\end{align*}
that is, the interval with endpoints $[0;b_1,b_2,\ldots, b_{s-1},b_s-1,1,m]$ (included if and only if $m>1$) and $[0;b_1,b_2,\ldots, b_{s-1},b_s-1,1,m+1]$ (not included). For the special case $k=b=1$, we define
\begin{align*}
    V^L_{1,m} =
    \begin{cases}
        (1/2, 1) & \text{if } m=1, \\
        ([0;m+1], [0;m]] & \text{if } m>1,
    \end{cases}
\end{align*}
and
\begin{align*}
    V^R_{1,m} =
    \begin{cases}
        ([0;1,1], [0;1,2]) & \text{if } m=1, \\
        [[0;1,m], [0;1,m+1]) & \text{if } m>1.
    \end{cases}
\end{align*}
Then the weight $\rho_{f,\theta_1,\theta_2}(b/k,x)$ is defined as
\begin{align}\label{def_weight}
    \rho_{f,\theta_1,\theta_2}\!\left(\frac{b}{k}, x\right)
    =
    \sum_{\substack{m \in \mathbb{Z} \\ \theta_1 \le m \le \theta_2}} f(m) \cdot
    \left(
        \mathbf{1}_{V^L_{b/k,m}}(x)
        +
        \mathbf{1}_{V^R_{b/k,m}}(x)
    \right),
    \qquad x \in [0,1].
\end{align}
Therefore, we have
\begin{align}\label{eq:S-via-rho}
    S_{f,\theta_1,\theta_2}(a/N)
    =
    \sum_{1 \le k \le N-1}
    \sum_{\substack{1 \le b \le k \\ (b,k)=1}}
    \rho_{f,\theta_1,\theta_2}\!\left(\frac{b}{k}, \frac{a}{N}\right).
\end{align}

\begin{rem}
Notice that we included the $m=1$ case for completeness. However, its contribution is negligible: since any continued fraction has length $\ll \log N$, the contribution from the digits $a_i=1$ is $\ll \log N$.
\end{rem}

\subsection{A flipping trick}
\noindent Assume $N \ge 3$ and set $\Omega(N) := \mathbb{Z}_N^*$. Since $N/2 \notin \Omega(N)$, we have the partition
\begin{align*}
    \Omega(N) = \Omega_{\mathrm{left}}(N) \;\sqcup\; \Omega_{\mathrm{right}}(N),
\end{align*}
where
\begin{align*}
    \Omega_{\mathrm{left}}(N) := \{a \in \Omega(N) : a < N/2\},
    \qquad
    \Omega_{\mathrm{right}}(N) := \{a \in \Omega(N) : a > N/2\}.
\end{align*}
For $a \in \Omega(N)$, write its canonical continued fraction expansion as $a/N = [0; a_1, \dots, a_\ell]$ with $a_\ell \ge 2$, and define the convergent denominators by $q_{-1}(a) = 0$, $q_0(a) = 1$, and
\begin{align*}
    q_i(a) = a_i\, q_{i-1}(a) + q_{i-2}(a) \qquad (1 \le i \le \ell),
\end{align*}
so that $q_\ell(a) = N$. Since $N \ge 3$,
\begin{align*}
    \Omega_{\mathrm{left}}(N) = \{a \in \Omega(N) : a_1 \ge 2\},
    \qquad
    \Omega_{\mathrm{right}}(N) = \{a \in \Omega(N) : a_1 = 1\}.
\end{align*}

\begin{prop}[Continued fractions under $\mathrm{flip}$]\label{prop:partner}
For $N \ge 3$, the map $\mathrm{flip}(a) = N - a$ is a bijection interchanging $\Omega_{\mathrm{left}}(N)$ and $\Omega_{\mathrm{right}}(N)$, with canonical expansions as follows.
\begin{enumerate}
    \item If $a \in \Omega_{\mathrm{left}}(N)$ has $a/N = [0; a_1, \dots, a_\ell]$, then
    \begin{align*}
        \frac{N - a}{N} = [0;\, 1,\, a_1 - 1,\, a_2,\, \dots,\, a_\ell].
    \end{align*}
    \item If $b \in \Omega_{\mathrm{right}}(N)$ has $b/N = [0; 1, b_2, \dots, b_r]$, then
    \begin{align*}
        \frac{N - b}{N} = [0;\, b_2 + 1,\, b_3,\, \dots,\, b_r].
    \end{align*}
\end{enumerate}
\end{prop}

\begin{proof}
These are standard facts in the literature; see \cite{AistleitnerBordaHauke2024}.
\end{proof}

Finally, for $a \in \Omega_{\mathrm{left}}(N)$ with canonical expansion $a/N = [0; a_1, \dots, a_\ell]$ ($a_1, a_\ell \ge 2$), reversal defines an involution $a \mapsto a^*$ on $\Omega_{\mathrm{left}}(N)$ via
\begin{align}\label{eq:reversal-def}
    \frac{a^*}{N} = [0;\, a_\ell, \dots, a_1],
\end{align}
whose convergent denominators satisfy the reflection identity
\begin{align}\label{eq:reflection-identity}
    q_i(a)\, q_{\ell - i}(a^*) + q_{i - 1}(a)\, q_{\ell - i - 1}(a^*) = N
    \qquad (0 \le i \le \ell).
\end{align}

\subsection{Auxiliary analytic results}
Next, we require the following result, which will allow us to discard the contribution from $\Omega_{\mathrm{plebe}}$.

\begin{thm}[{\cite[Theorem~12]{AistleitnerBordaHauke2024}}]\label{thm:ABH12}
Let $N \ge 3$ and $1 \le \theta_1 \le \theta_2$ be integers. For any non-decreasing $f : \mathbb{N} \to [0,\infty)$ with $f(m) \le m$,
\begin{align*}
    \frac{1}{\varphi(N)}
    \sum_{a \in \mathbb{Z}_N^*} S_{f,\theta_1,\theta_2}\!\left(\frac{a}{N}\right)
    \ll
    \left(1 + \log\frac{\theta_2}{\theta_1}\right) \log N \log\log N,
\end{align*}
with an absolute implied constant. Moreover, for any fixed $C > 0$, if $\theta_2 \le (\log N)^C$, then
\begin{align*}
    \frac{1}{\varphi(N)}
    \sum_{a \in \mathbb{Z}_N^*} S_{f,\theta_1,\theta_2}\!\left(\frac{a}{N}\right)
    \ll_C
    \left(1 + \log\frac{\theta_2}{\theta_1}\right) \log N.
\end{align*}
\end{thm}

We also record the following elementary tail bound for $M(a/N) := A_1(a) = \max_{1 \le i \le \ell} a_i$.

\begin{lem}\label{lem:Mdistribution-markov}
For all $N \ge 2$ and all $t > 0$,
\begin{align*}
    \frac{1}{\varphi(N)}
    \left|
    \left\{
        a \in \mathbb{Z}_N^* : M\!\left(\frac{a}{N}\right) \ge t \log N
    \right\}
    \right|
    \ll
    \frac{\log N}{t},
\end{align*}
with an absolute implied constant.
\end{lem}
\begin{proof}
Since $M(a/N) \le S(a/N)$ pointwise, Markov's inequality together with the bound $\sum_{a \in \mathbb{Z}_N^*} S(a/N) \ll \varphi(N) \log^2 N$ gives
\begin{align*}
    \frac{1}{\varphi(N)}
    \left|
    \left\{
        a \in \mathbb{Z}_N^* : M\!\left(\frac{a}{N}\right) \ge t \log N
    \right\}
    \right|
    \le
    \frac{1}{t \log N} \cdot \frac{1}{\varphi(N)}
    \sum_{a \in \mathbb{Z}_N^*} S\!\left(\frac{a}{N}\right)
    \ll
    \frac{\log N}{t},
\end{align*}
uniformly for all $N \ge 2$ and all $t > 0$.
\end{proof}

Finally, to bound divisor sums in arithmetic progressions in the diarchy case, we recall the following Brun-Titchmarsh theorem for multiplicative functions due to Shiu \cite{Shiu}.

\begin{thm}[Shiu]\label{thm:shiu}
Let $f : \mathbb{N} \to [0, \infty)$ be a multiplicative function and let $A_1 \ge 1$ and $A_2(\varepsilon) > 0$ be constants satisfying $f(p^\ell) \le A_1^\ell$ for all primes $p$ and integers $\ell \ge 1$, and $f(n) \le A_2(\varepsilon)\,n^\varepsilon$ for all $n \ge 1$ and every $\varepsilon > 0$. Let $0 < \alpha, \beta < 1/2$ be fixed. Then, for all sufficiently large $x$, uniformly for integers $a, k \ge 1$ with $\gcd(a, k) = 1$, $k < y^{1-\alpha}$, and $x^\beta < y \le x$,
\begin{align*}
    \sum_{\substack{x - y < n \le x \\ n \equiv a \pmod{k}}} f(n)
    \ll
    \frac{y}{\varphi(k)\log x}
    \exp\!\left(\sum_{\substack{p \le x \\ p \nmid k}} \frac{f(p)}{p}\right),
\end{align*}
where the implied constant depends only on $\alpha, \beta, A_1, A_2$.
\end{thm}

\section{Contributions of the plebe and three or more lords}\label{sec:keylemmas}

From now on, we assume $N$ is sufficiently large and we fix $f(N) := \log N$, so that $R = (\log N)^2$, and $H := (\log N)^{2026}$.

\subsection{Contribution from the plebe}

\begin{lem}[Contribution from the plebe]\label{lem:plebe}
With $H = (\log N)^{2026}$, we have
\begin{align*}
    \frac{1}{\varphi(N)}
    \sum_{a \in \Omega_{\mathrm{plebe}}} S\!\left(\frac{a}{N}\right)
    \ll \log N \log\log N.
\end{align*}
\end{lem}
\begin{proof}
For every $a \in \Omega_{\mathrm{plebe}}$ we have $a_i < H$ for all $i$, so $S(a/N) = S_{x,1,H}(a/N)$; by positivity and Theorem~\ref{thm:ABH12} with $f(m) = m$, $\theta_1 = 1$, $\theta_2 = H$,
\begin{align*}
    \frac{1}{\varphi(N)}
    \sum_{a \in \Omega_{\mathrm{plebe}}} S\!\left(\frac{a}{N}\right)
    \le
    \frac{1}{\varphi(N)}
    \sum_{a \in \mathbb{Z}_N^*} S_{x,1,H}\!\left(\frac{a}{N}\right)
    \ll
    (1 + \log H)\log N
    \ll
    \log N \log\log N.
\end{align*}
\end{proof}

\subsection{Contribution from the higher lords}
\noindent We now turn to bounding the contribution from $\Omega_{\mathrm{lords}}^{(n)}$ for $n \ge 3$. For $X \ge H$, define
\begin{align}\label{eq:lord-divisione-dyadic}
    \Omega_{\mathrm{lords}}^{(n)}(X)
    :=
    \bigl\{ a \in \Omega_{\mathrm{lords}}^{(n)} : X \le A_1(a) < 2X \bigr\}.
\end{align}
Clearly, we can restrict to $X < N^{1/3} R^{2/3}$, for otherwise \eqref{eq:lord-divisione-dyadic} is empty. Now, $\bigcup_{n \ge 3} \Omega_{\mathrm{lords}}^{(n)}$ is covered by $\ll \log N$ dyadic scales $X = 2^m H \in [H, N^{1/3} R^{2/3})$, and on $\Omega_{\mathrm{lords}}^{(n)}(X)$, every lord $A_j(a)$ sits in $(X/R, 2X)$.

\begin{lem}[Lord detection at scale $X$, $n \ge 3$]\label{lem:lord-detect-v2}
Let $H \le X < N^{1/3} R^{2/3}$. Then
\begin{align*}
    \sum_{n \ge 3} \sum_{a \in \Omega_{\mathrm{lords}}^{(n)}(X)} S\!\left(\frac{a}{N}\right)
    \ll
    X \log N
    \sum_{1 \le k < \sqrt{NR/X}}
    \sum_{\substack{b \in \mathbb{Z}_k^* \\ M(b/k) > X/R}}
    \sum_{a \in \mathbb{Z}_N^*}
    \rho_{1, X/R, 2X+1}\!\left(\frac{b}{k}, \frac{a}{N}\right).
\end{align*}
\end{lem}
\begin{proof}
Set $\mathcal{A} := \bigcup_{n \ge 3} \Omega_{\mathrm{lords}}^{(n)}(X)$. Since $\mathcal{A} \subseteq \Omega(N) = \Omega_{\mathrm{left}}(N) \sqcup \Omega_{\mathrm{right}}(N)$, we have
\begin{align*}
    \mathcal{A} = \bigl(\mathcal{A} \cap \Omega_{\mathrm{left}}(N)\bigr) \;\sqcup\; \bigl(\mathcal{A} \cap \Omega_{\mathrm{right}}(N)\bigr).
\end{align*}
For every $a \in \Omega_{\mathrm{lords}}^{(n)}(X)$, we have $S(a/N) \le \ell(a/N) A_1(a) \ll X \log N$, so
\begin{align}\label{eq:lord-split-lr}
    \sum_{a \in \mathcal{A}} S\!\left(\frac{a}{N}\right)
    \ll
    X \log N \left(
        \bigl|\mathcal{A} \cap \Omega_{\mathrm{left}}(N)\bigr|
        +
        \bigl|\mathcal{A} \cap \Omega_{\mathrm{right}}(N)\bigr|
    \right).
\end{align}
Define
\begin{align*}
    \mathcal{L}(X)
    :=
    \bigl\{
        c \in \Omega_{\mathrm{left}}(N) :
        c/N = [0; c_1, \dots, c_r]\ \text{has at least three partial quotients in } (X/R, 2X+1]
    \bigr\}.
\end{align*}
Clearly $\mathcal{A} \cap \Omega_{\mathrm{left}}(N) \subseteq \mathcal{L}(X)$. Moreover, if $a \in \mathcal{A} \cap \Omega_{\mathrm{right}}(N)$ has $a/N = [0; 1, a_2, \dots, a_\ell]$, then $a_1 = 1 < X/R$ is not a lord, so by Proposition~\ref{prop:partner}, its image $\mathrm{flip}(a) \in \Omega_{\mathrm{left}}(N)$ satisfies $\mathrm{flip}(a)/N = [0; a_2 + 1, a_3, \dots, a_\ell]$ and still has at least three partial quotients in $(X/R, 2X+1]$. Since $\mathrm{flip} : \Omega_{\mathrm{right}}(N) \to \Omega_{\mathrm{left}}(N)$ is a bijection, it follows that $\bigl|\mathcal{A} \cap \Omega_{\mathrm{right}}(N)\bigr| \le |\mathcal{L}(X)|$, and \eqref{eq:lord-split-lr} becomes
\begin{align}\label{eq:lord-to-L}
    \sum_{a \in \mathcal{A}} S\!\left(\frac{a}{N}\right)
    \ll
    X \log N \, |\mathcal{L}(X)|.
\end{align}

Fix $c \in \mathcal{L}(X)$ with canonical expansion $c/N = [0; c_1, \dots, c_r]$ ($c_1, c_r \ge 2$), and pick indices $1 \le j_1 < j_2 < j_3 \le r$ such that $c_{j_1}, c_{j_2}, c_{j_3} \in (X/R, 2X+1]$. Let $c^* \in \Omega_{\mathrm{left}}(N)$ be the reversed fraction $c^*/N = [0; c_r, \dots, c_1]$, so that
\begin{align*}
    &[0;\ \underbrace{c_1,\dots,\boldsymbol{c_{j_1}},\dots,c_{j_2-1}}_{b/k},\ 
    \boldsymbol{c_{j_2}},\dots,
    \boldsymbol{c_{j_3}},\dots,c_r], \\[2ex]
    &[0;\ \underbrace{c_r,\dots,\boldsymbol{c_{j_3}},\dots,c_{j_2+1}}_{b'/k'},\ 
    \boldsymbol{c_{j_2}},\dots,
    \boldsymbol{c_{j_1}},\dots,c_1].
\end{align*}
Set $k := q_{j_2 - 1}(c)$ and $k' := q_{r - j_2}(c^*)$. By the reflection identity \eqref{eq:reflection-identity} applied to $c \in \Omega_{\mathrm{left}}(N)$ at $i = j_2$,
\begin{align*}
    q_{j_2}(c)\, q_{r - j_2}(c^*) + q_{j_2 - 1}(c)\, q_{r - j_2 - 1}(c^*) = N.
\end{align*}
Since $j_2 \ge 2$, we have $q_{j_2}(c) = c_{j_2}\, q_{j_2 - 1}(c) + q_{j_2 - 2}(c) > c_{j_2} k > (X/R)\,k$, whence
\begin{align*}
    \frac{X}{R}\, k k' < N,
    \qquad\text{and therefore}\qquad
    \min(k, k') < \sqrt{\frac{NR}{X}}.
\end{align*}

If $k < \sqrt{NR/X}$, let $b/k = [0; c_1, \dots, c_{j_2 - 1}]$ be the $(j_2 - 1)$-st convergent of $c/N$. If $c_{j_2 - 1} \ge 2$, this expansion is canonical and $c/N \in V^L_{b/k, c_{j_2}}$; if $c_{j_2 - 1} = 1$, then $j_1 \le j_2 - 2$ and we can rewrite it in canonical form as $[0; c_1, \dots, c_{j_2 - 2} + 1]$, preserving or incrementing $c_{j_1}$, and $c/N \in V^R_{b/k, c_{j_2}}$. In both cases $M(b/k) > X/R$ and $\rho_{1, X/R, 2X+1}(b/k, c/N) \ge 1$. Analogously, if $k' < \sqrt{NR/X}$, the prefix $b'/k' = [0; c_r, \dots, c_{j_2 + 1}]$ of $c^*/N$ satisfies $M(b'/k') > X/R$ and $\rho_{1, X/R, 2X+1}(b'/k', c^*/N) \ge 1$. Consequently,
\begin{align*}
    |\mathcal{L}(X)|
    &\le
    \sum_{c \in \mathcal{L}(X)}
    \sum_{1 \le k < \sqrt{NR/X}}
    \sum_{\substack{b \in \mathbb{Z}_k^* \\ M(b/k) > X/R}}
    \left(
        \rho_{1, X/R, 2X+1}\!\left(\frac{b}{k}, \frac{c}{N}\right)
        +
        \rho_{1, X/R, 2X+1}\!\left(\frac{b}{k}, \frac{c^*}{N}\right)
    \right) \\
    &\le
    2 \sum_{1 \le k < \sqrt{NR/X}}
    \sum_{\substack{b \in \mathbb{Z}_k^* \\ M(b/k) > X/R}}
    \sum_{a \in \mathbb{Z}_N^*}
    \rho_{1, X/R, 2X+1}\!\left(\frac{b}{k}, \frac{a}{N}\right),
\end{align*}
where the last step uses that $c \mapsto c^*$ is an involution on $\Omega_{\mathrm{left}}(N) \subseteq \mathbb{Z}_N^*$. Substituting this into \eqref{eq:lord-to-L} completes the proof.
\end{proof}

Summing over the dyadic scales $X = 2^m H \in [H, N^{1/3} R^{2/3})$, we obtain the following estimate for the higher lords.

\begin{lem}[Higher lords, $n \ge 3$]\label{lem:higher-lords}
With $R = (\log N)^2$ and $H = (\log N)^{2026}$, we have
\begin{align*}
    \frac{1}{\varphi(N)}
    \sum_{n \ge 3}
    \sum_{a \in \Omega_{\mathrm{lords}}^{(n)}} S\!\left(\frac{a}{N}\right)
    \ll 1.
\end{align*}
\end{lem}
\begin{proof}
Fix a dyadic scale $X = 2^m H \in [H, N^{1/3} R^{2/3})$ and set
\begin{align*}
    B_k := \{b \in \mathbb{Z}_k^* : M(b/k) > X/R\}.
\end{align*}
Note that $B_k = \emptyset$ for $k \le X/R$, so we may assume $k > X/R \ge 3$.

For each fixed $k$ and $b \in B_k$, the function $\rho_{1, X/R, 2X+1}(b/k, \cdot)$ is the sum of the indicators of two intervals, each a union of contiguous cylinders:
\begin{align*}
    J^L(b/k) := \bigcup_{X/R \le m \le 2X+1} V^L_{b/k, m},
    \qquad
    J^R(b/k) := \bigcup_{X/R \le m \le 2X+1} V^R_{b/k, m}.
\end{align*}
Writing $b/k = [0; b_1, \dots, b_s]$ with $q_{s-1} < k$, we see that the cylinder lengths satisfy
\begin{align*}
    \lambda(V^L_{b/k, m})
    &=
    \frac{1}{(mk + q_{s-1})((m+1)k + q_{s-1})}
    <
    \frac{1}{m(m+1)k^2}, \\
    \lambda(V^R_{b/k, m})
    &=
    \frac{1}{((m+1)k - q_{s-1})((m+2)k - q_{s-1})}
    <
    \frac{1}{m(m+1)k^2}.
\end{align*}
Telescoping over $m \ge X/R$ gives
\begin{align*}
    \lambda(J^L(b/k)) + \lambda(J^R(b/k))
    \le
    \frac{2}{k^2} \sum_{m \ge X/R} \frac{1}{m(m+1)}
    \le
    \frac{2 R}{X k^2}.
\end{align*}
Since any interval $J \subseteq [0,1]$ contains at most $N \lambda(J) + 1$ points of $\{a/N : a \in \mathbb{Z}_N^*\}$, we obtain
\begin{align*}
    \sum_{a \in \mathbb{Z}_N^*} \rho_{1, X/R, 2X+1}\!\left(\frac{b}{k}, \frac{a}{N}\right)
    =
    \sum_{a \in \mathbb{Z}_N^*} \bigl(\mathbf{1}_{J^L(b/k)}(a/N) + \mathbf{1}_{J^R(b/k)}(a/N)\bigr)
    \le
    \frac{2 N R}{X k^2} + 2.
\end{align*}

By Lemma~\ref{lem:Mdistribution-markov} applied to the denominator $k \ge 3$ with $t = X/(R \log k)$, we have
\begin{align*}
    |B_k|
    \ll
    \varphi(k)\,\frac{R (\log k)^2}{X}
    \le
    \varphi(k)\,\frac{R (\log N)^2}{X}.
\end{align*}
Summing over $1 \le k < \sqrt{NR/X}$ and using $N/\varphi(N) \ll \log\log N$, we deduce
\begin{align*}
    &\frac{1}{\varphi(N)}
    \sum_{1 \le k < \sqrt{NR/X}} \sum_{b \in B_k} \sum_{a \in \mathbb{Z}_N^*} \rho_{1, X/R, 2X+1}\!\left(\frac{b}{k}, \frac{a}{N}\right) \\
    &\qquad\ll
    \frac{R (\log N)^2}{X\,\varphi(N)}
    \sum_{1 \le k < \sqrt{NR/X}} \varphi(k)\left(\frac{2 N R}{X k^2} + 2\right) \\
    &\qquad\ll
    \frac{N}{\varphi(N)} \frac{R^2 (\log N)^3}{X^2}
    +
    \frac{N}{\varphi(N)} \frac{R^2 (\log N)^2}{X^2} \\
    &\qquad\ll
    \frac{R^2 (\log N)^3 \log\log N}{X^2}.
\end{align*}
Inserting this into Lemma~\ref{lem:lord-detect-v2} gives, for each dyadic scale $X$,
\begin{align*}
    \frac{1}{\varphi(N)}
    \sum_{n \ge 3}
    \sum_{a \in \Omega_{\mathrm{lords}}^{(n)}(X)} S\!\left(\frac{a}{N}\right)
    \ll
    \frac{R^2 (\log N)^4 \log\log N}{X}.
\end{align*}
Summing over the scales $X = 2^m H \in [H, N^{1/3} R^{2/3})$ and recalling that $R = (\log N)^2$ completes the proof.
\end{proof}

\section{Contribution from the diarchies}

The case of two lords cannot be handled as above. Indeed, in the proof of Lemma~\ref{lem:higher-lords} we made crucial use of the fact that when there are three or more lords, we can detect one of them via $\rho_{1, X/R, 2X+1}(b/k, a/N)$ for a prefix $b/k$ with $k < \sqrt{NR/X}$ while still forcing $b/k$ to contain another lord. When there are only two lords $a_{j_1}, a_{j_2}$ ($j_1 < j_2$), this is in general no longer true: a typical $a/N \in \Omega_{\mathrm{lords}}^{(2)}$ has one lord on the left ($j_1 \le \ell/2$) and the other on the right ($j_2 > \ell/2$). To remedy this, we modify the argument of Liehl~\cite{Liehl1983} (which traces back to Heilbronn~\cite{Heilbronn1968} and Estermann~\cite{Estermann1930}).

For positive reals $X_1, X_2$, define
\begin{align*}
    \Omega_{\mathrm{lords}}^{(2)}(X_1, X_2)
    :=
    \Bigl\{ a \in \mathbb{Z}_N^* :\ & \exists\, 1 \le j_1 < j_2 \le \ell(a/N) \\
    &\text{with}\ a_{j_1} \in [X_1, 2X_1],\ a_{j_2} \in [X_2, 2X_2] \Bigr\}.
\end{align*}
\begin{lem}[Divisor-sum reduction for two lords]\label{lem:diarchy-reduction}
For any dyadic pair $(X_1, X_2)$ with $X_1, X_2 \ge 1$ and $2 \le X_1 X_2 \le N$, set $Z := N/(X_1 X_2)$. Then
\begin{align}\label{eq:omega-divisor-bound}
    |\Omega_{\mathrm{lords}}^{(2)}(X_1, X_2)|
    \ll
    \sum_{\delta \in \{\pm 1\}}
    \sum_{d_1, d_2 \le Z} \min(d_1, d_2)
    \sum_{\substack{q_0, p_0, s_0 \ge 1 \\ q_0 p_0 s_0 \le Y}}
    \tau(d q_0 N - \delta d_1 d_2 p_0 s_0),
\end{align}
where $d := \operatorname{lcm}(d_1, d_2)$ and $Y := Z/(d d_1 d_2)$.
\end{lem}
\begin{proof}
Let us introduce, for $q\geq 1$, the matrices
\begin{align*}
    E_q = \bigl(\begin{smallmatrix} 0 & 1 \\ 1 & q \end{smallmatrix}\bigr).
\end{align*}
For $a \in \Omega_{\mathrm{lords}}^{(2)}(X_1, X_2)$ with $a/N = [0; a_1, \dots, a_\ell]$, the matrix
\begin{align*}
    M
    =
    E_{a_1} \cdots E_{a_\ell}
    =
    \begin{pmatrix} 0 & 1 \\ 1 & a_1 \end{pmatrix}
    \cdots
    \begin{pmatrix} 0 & 1 \\ 1 & a_\ell \end{pmatrix}
    \qquad \text{satisfies} \qquad
    M \begin{pmatrix} 0 \\ 1 \end{pmatrix}
    =
    \begin{pmatrix} a \\ N \end{pmatrix},
\end{align*}
and factors at the two lord positions as
\begin{align*}
    M
    =
    P\,E_{a_{j_1}}\,Q\,E_{a_{j_2}}\,S
    =
    \begin{pmatrix} \cdot & \cdot \\ p_1 & p_2 \end{pmatrix}
    \begin{pmatrix} 0 & 1 \\ 1 & a_{j_1} \end{pmatrix}
    \begin{pmatrix} q_{11} & q_{12} \\ q_{21} & q \end{pmatrix}
    \begin{pmatrix} 0 & 1 \\ 1 & a_{j_2} \end{pmatrix}
    \begin{pmatrix} \cdot & s_1 \\ \cdot & s_2 \end{pmatrix},
\end{align*}
where
\begin{align*}
P=\prod_{j=1}^{j_1-1}E_{a_j},
\qquad
Q=\prod_{j=j_1+1}^{j_2-1}E_{a_j},
\qquad
S=\prod_{j=j_2+1}^{\ell}E_{a_j}.
\end{align*}
By a direct calculation, we see that $p_2, q, s_2 \ge 1$, $0 \le p_1 \le p_2$, $0 \le s_1 \le s_2$, $q_{11} \ge 0$, and $0\le q_{12}, q_{21}\le q$. Moreover, $\gcd(p_1, p_2) = \gcd(s_1, s_2) = 1$ and $\delta := \det Q = q_{11} q - q_{12} q_{21} \in \{\pm 1\}$. Now set
\begin{align}\label{eq:x-split-pre-denominatore}
    x := p_1 + a_{j_1} p_2
\end{align}
and
\begin{align}\label{eq:y-split-post-denominatore}
    y := s_1 + a_{j_2} s_2.
\end{align}
The bottom-right entry of $M$ gives the exact identity
\begin{align*}
    N = q x y + q_{21} x s_2 + q_{12} p_2 y + q_{11} p_2 s_2.
\end{align*}
In particular, $N \ge q x y \ge q p_2 s_2 X_1 X_2$, so
\begin{align*}
    q p_2 s_2 \le Z = \frac{N}{X_1 X_2}.
\end{align*}
Multiplying the identity for $N$ by $q$ and using $q_{11} q - q_{12} q_{21} = \delta$, we obtain
\begin{align}\label{eq:diarchy-factor}
    q N - \delta p_2 s_2 = (q x + q_{12} p_2)(q y + q_{21} s_2) =: u v,
\end{align}
where $u, v \ge 1$ and $qN - \delta p_2 s_2 \ge N/2 \ge 1$.
We now fix the tuple $(q, p_2, s_2, \delta)$ and a divisor $u \mid (q N - \delta p_2 s_2)$ and upper bound the number of tuples $(P, a_{j_1}, Q, a_{j_2}, S)$.
\begin{itemize}
    \item We first upper bound the number of options for $Q$. Since $u=qx+q_{12}p_2$, we have
    \begin{align}\label{eq:Q-split-counting}
    q_{12} p_2 \equiv u \pmod{q}.
    \end{align}
    But $u$ and $p_2$ are fixed and $0\le q_{12}\le q$. Therefore \eqref{eq:Q-split-counting} determines $q_{12}$ up to $\ll \gcd(p_2, q)$ choices. Since $q_{12} q_{21} \equiv -\delta \pmod q$ and $\gcd(q_{12},q)=1$, any $q_{12}$ determines $q_{21}$ modulo $q$, hence up to $\ll 1$ choices in the allowed range. Now, since fixing $u$ determines $v$, we apply the same argument with $v$, using that $q_{21}$ is also invertible modulo $q$. This allows us to conclude that the number of pairs $(q_{12}, q_{21})$ is $\ll \min\bigl(\gcd(p_2,q), \gcd(s_2, q)\bigr)$. Clearly, the tuple $(q, q_{12}, q_{21}, \delta)$ determines $Q$ (via $q_{11} = (\delta + q_{12}q_{21})/q$).
    \item Turning now to $P$ and $S$, fixing $(q, p_2, s_2, \delta, u, q_{12}, q_{21})$ determines $x = (u - q_{12} p_2)/q$ and $y = (v - q_{21} s_2)/q$. Reducing \eqref{eq:x-split-pre-denominatore} and \eqref{eq:y-split-post-denominatore} modulo $p_2$ and $s_2$, respectively, we see that there are at most two solutions for $p_1 \in [0, p_2]$ with $p_1 \equiv x \pmod{p_2}$ and for $s_1 \in [0, s_2]$ with $s_1 \equiv y \pmod{s_2}$, leaving $\ll 1$ pairs $(a_{j_1}, p_1)$ and $(a_{j_2}, s_1)$. By B\'ezout's identity, for fixed $(p_1, p_2)$ and $\det P \in \{\pm 1\}$, the top row $(p_{11}, p_{12})$ of $P$ is determined up to adding integer multiples of $(p_1, p_2)$. Since $P = I$ when $(p_1, p_2) = (0,1)$ and otherwise $0 \le p_{11} \le p_{12} \le p_2$ and $0 \le p_{11} \le p_1 \le p_2$, there are at most two choices for $P$. Similarly, $(s_1, s_2)$ determines $S$ uniquely (since $a_\ell \ge 2$). This proves that for any fixed tuple $(q, p_2, s_2, \delta, u, q_{12}, q_{21})$ we have $\ll 1$ candidates for $P, S$.
\end{itemize}
Therefore, we only need to consider the number of divisors of $qN-\delta p_2s_2$. Grouping by $d_1 := \gcd(p_2, q)$, $d_2 := \gcd(s_2, q)$, $d := \operatorname{lcm}(d_1, d_2)$, and writing $p_2 = d_1 p_0$, $s_2 = d_2 s_0$, $q = d q_0$, we obtain \eqref{eq:omega-divisor-bound}.
\end{proof}

\begin{lem}[Bound on $|\Omega_{\mathrm{lords}}^{(2)}(X_1, X_2)|$]\label{lem:two-lords-dyadic}
Set $W := \exp\bigl(\frac{4\log N}{\log\log N}\bigr)$. For all sufficiently large $N$ and any dyadic pair $(X_1, X_2)$ with $X_1, X_2 \ge 1$ and $2 \le X_1 X_2 \le N$,
\begin{align*}
    |\Omega_{\mathrm{lords}}^{(2)}(X_1, X_2)|
    \ll
    \begin{cases}
        W\,\dfrac{N (\log N)^2}{X_1 X_2} & \text{if } X_1 X_2 > W^3, \\[2ex]
        \dfrac{N (\log N)^5}{X_1 X_2} & \text{if } X_1 X_2 \le W^3.
    \end{cases}
\end{align*}
\end{lem}
\begin{proof}
Starting from Lemma~\ref{lem:diarchy-reduction}, we assume without loss of generality that $\delta = 1$, the case $\delta = -1$ being completely analogous.

If $X_1 X_2 \le W^3$, then $Z = N/(X_1 X_2) \ge N/W^3$, and we split the right-hand side of \eqref{eq:omega-divisor-bound} into three parts:
\begin{align*}
    S_1(Z) &: \quad d d_1 d_2 > Z^{1/4}, \\
    S_2(Z) &: \quad d d_1 d_2 \le Z^{1/4} \ \text{ and }\ m_0 := p_0 s_0 \le Y^{1/2}, \\
    S_3(Z) &: \quad d d_1 d_2 \le Z^{1/4} \ \text{ and }\ m_0 := p_0 s_0 > Y^{1/2}.
\end{align*}

\emph{Case 1, $S_1(Z)$:} By the Wigert bound \cite[Theorem~I.5.4]{Tenenbaum}, we have $\tau(n) \le W$ for all $1 \le n < 2N^2$, whence
\begin{align*}
    S_1(Z)
    \ll
    W Z (\log N)^2
    \sum_{\substack{d_1, d_2 \le Z \\ d d_1 d_2 > Z^{1/4}}}
    \frac{\min(d_1, d_2)}{d d_1 d_2}.
\end{align*}
By symmetry, we may assume $1 \le d_1 \le d_2$. Since $d = \operatorname{lcm}(d_1, d_2) \le d_1 d_2 \le d_2^2$, the condition $d d_1 d_2 > Z^{1/4}$ implies $d_2^4 \ge d d_1 d_2 > Z^{1/4}$, whence $d_2 > Z^{1/16}$. Setting $a := \gcd(d_1, d_2)$ (so $d = d_1 d_2 / a$), we obtain
\begin{align*}
    S_1(Z)
    &\ll
    W Z (\log N)^2
    \sum_{Z^{1/16} < d_2 \le Z} \frac{1}{d_2^2}
    \sum_{a \mid d_2}
    \sum_{\substack{1 \le d_1 \le d_2 \\ a \mid d_1}} \frac{a}{d_1} \\
    &\ll
    W Z (\log N)^3
    \sum_{Z^{1/16} < d_2 \le Z} \frac{\tau(d_2)}{d_2^2} \\
    &\ll
    W^2 Z (\log N)^3 \sum_{d_2 > Z^{1/16}} \frac{1}{d_2^2} \\
    &\ll
    Z^{1 - \frac{1}{32}}.
\end{align*}

\emph{Case 2, $S_2(Z)$:} Here $Y = Z/(d d_1 d_2) \ge Z^{3/4}$. Fix $d_1, d_2, p_0, s_0$ with $m_0 = p_0 s_0 \le Y^{1/2}$, and set
\begin{align*}
    Q := \frac{Y}{m_0} \ge Y^{1/2} > N^{1/4},
    \qquad
    A_0 := d N,
    \qquad
    B_0 := d_1 d_2 m_0,
    \qquad
    h := \gcd(A_0, B_0),
\end{align*}
together with $A_1 := A_0 / h$ and $B_1 := B_0 / h$, so that $\gcd(A_1, B_1) = 1$. Since $B_0 < A_0$, we have $B_1 < A_1$, so $n = A_1 q_0 - B_1 \ge 1$ for all $1 \le q_0 \le Q$. As $q_0$ varies over $[1, Q]$, $n$ runs over the arithmetic progression $n \equiv -B_1 \pmod{A_1}$ in $[1, x]$, where $x := A_1 Q \le N^2$. Since $Q > 2N^{1/4}$, we have $A_1/x = 1/Q < \frac{1}{2}N^{-1/4} \le x^{-1/8}$. Therefore, the inner $q_0$-sum in $S_2(Z)$ is $\sum_{1 \le q_0 \le Q} \tau(A_0 q_0 - B_0)$, and applying Theorem~\ref{thm:shiu} with $y = x$ and $\alpha = 1/8$, and bounding the product by Mertens gives
\begin{align*}
    \sum_{1 \le q_0 \le Q} \tau(A_0 q_0 - B_0)
    &\le
    \tau(d_1 d_2 m_0) \sum_{\substack{1 \le n \le x \\ n \equiv -B_1 \pmod{A_1}}} \tau(n) \\
    &\ll
    \tau(d_1 d_2 m_0)\,\frac{x}{\varphi(A_1)\log x}\,(\log x)^2 \left(\frac{\varphi(A_1)}{A_1}\right)^2 \\
    &\ll
    \tau(d_1 d_2 m_0)\,\frac{Y}{m_0}\log N.
\end{align*}
Summing over $m_0 = p_0 s_0 \le Y^{1/2}$, we obtain
\begin{align*}
    S_2(Z)
    &\ll
    \sum_{d_1, d_2 \le Z} \min(d_1, d_2)\,\tau(d_1 d_2)
    \sum_{m_0 \le Y^{1/2}} \tau(m_0)^2\,\frac{Y}{m_0}\log N \\
    &\ll
    Z (\log N)^5
    \sum_{d_1, d_2 \ge 1} \frac{\min(d_1, d_2)\,\tau(d_1 d_2)}{d d_1 d_2}.
\end{align*}
Writing the sum over $d_1, d_2$ as in Case~1, we conclude that $\sum_{d_1, d_2 \ge 1} \min(d_1, d_2)\,\tau(d_1 d_2)/(d d_1 d_2) \ll 1$, whence $S_2(Z) \ll Z (\log N)^5$.

\emph{Case 3, $S_3(Z)$:} Here $Y \ge Z^{3/4}$ and $1 \le q_0 < Y^{1/2}$. Fix $d_1, d_2$, and $q_0$, and set $M := Y/q_0 > Y^{1/2} > N^{1/4}$. Put $h := \gcd(d q_0 N, d_1 d_2)$, $A := d q_0 N / h$, and $B := d_1 d_2 / h$. Since $B M = Z/(h d q_0) \le N/(2h) < A$, we have $A - B m_0 > 0$ for all $1 \le m_0 \le M$. Grouping by $m_0 = p_0 s_0$ (with multiplicity $\tau(m_0)$), by submultiplicativity and Cauchy-Schwarz,
\begin{align*}
    &\sum_{Y^{1/2} < m_0 \le M} \tau(m_0)\,\tau(d q_0 N - d_1 d_2 m_0) \\
    &\qquad\le
    \tau(d_1 d_2)
    \left(\sum_{1 \le m_0 \le M} \tau(m_0)^2\right)^{1/2}
    \left(\sum_{1 \le m_0 \le M} \tau(A - B m_0)^2\right)^{1/2}.
\end{align*}
The first sum is $\ll M (\log N)^3$. Applying Theorem~\ref{thm:shiu} again to the second sum, we have
\begin{align*}
    \sum_{1 \le m_0 \le M} \tau(A - B m_0)^2
    \ll
    \frac{B M}{\varphi(B)\log A}\,(\log A)^4 \left(\frac{\varphi(B)}{B}\right)^4
    \ll
    M (\log N)^3.
\end{align*}
Hence the inner $m_0$-sum satisfies
\begin{align*}
    \sum_{Y^{1/2} < m_0 \le M} \tau(m_0)\,\tau(d q_0 N - d_1 d_2 m_0)
    \ll
    \tau(d_1 d_2)\,\frac{Y}{q_0}(\log N)^3.
\end{align*}
Summing over $1 \le q_0 < Y^{1/2}$ and bounding the $(d_1, d_2)$-sum as in Case~2 gives
\begin{align*}
    S_3(Z)
    \ll
    Z (\log N)^4
    \sum_{d_1, d_2 \ge 1} \frac{\min(d_1, d_2)\,\tau(d_1 d_2)}{d d_1 d_2}
    \ll
    Z (\log N)^4.
\end{align*}

Altogether, we have
\begin{align*}
    |\Omega_{\mathrm{lords}}^{(2)}(X_1, X_2)|
    \ll
    Z (\log N)^5
    =
    \frac{N (\log N)^5}{X_1 X_2}
\end{align*}
when $X_1 X_2 \le W^3$.

If $X_1 X_2 > W^3$, we apply the Wigert bound pointwise in \eqref{eq:omega-divisor-bound}, obtaining
\begin{align*}
    |\Omega_{\mathrm{lords}}^{(2)}(X_1, X_2)|
    &\ll
    W \sum_{d_1, d_2 \le Z} \min(d_1, d_2)
    \sum_{\substack{q_0, p_0, s_0 \ge 1 \\ q_0 p_0 s_0 \le Y}} 1 \\
    &\ll
    W Z (\log N)^2 \sum_{d_1, d_2 \ge 1} \frac{\min(d_1, d_2)}{d d_1 d_2} \\
    &\ll
    W\,\frac{N (\log N)^2}{X_1 X_2},
\end{align*}
where the $(d_1, d_2)$-sum is $\ll 1$ as in Case~1 above.
\end{proof}

\begin{lem}[Two lords, $n = 2$]\label{lem:diarchies}
With $R = (\log N)^2$ and $H = (\log N)^{2026}$, we have
\begin{align*}
    \frac{1}{\varphi(N)}
    \sum_{a \in \Omega_{\mathrm{lords}}^{(2)}} S\!\left(\frac{a}{N}\right)
    \ll 1.
\end{align*}
\end{lem}
\begin{proof}
For $a \in \Omega_{\mathrm{lords}}^{(2)}$, the two lords sit at some positions $1 \le j_1 < j_2 \le \ell(a/N)$ with $\max(a_{j_1}, a_{j_2}) = A_1(a) \ge H$, $\min(a_{j_1}, a_{j_2}) = A_2(a) > A_1(a)/R$, and $S(a/N) \ll A_1(a)$. Decomposing $a_{j_1} \in [X_1, 2X_1]$ and $a_{j_2} \in [X_2, 2X_2]$ into dyadic scales $X_1, X_2 \in 2^{\mathbb{Z}_{\ge 0}}$, we obtain
\begin{align}\label{eq:diarchy-dyadic-sum}
    \frac{1}{\varphi(N)} \sum_{a \in \Omega_{\mathrm{lords}}^{(2)}} S\!\left(\frac{a}{N}\right)
    \ll
    \frac{1}{\varphi(N)}
    \sum_{\substack{X_1, X_2 \in 2^{\mathbb{Z}_{\ge 0}} \\ H/2 \le X_1 \le N \\ X_1/(2R) \le X_2 \le X_1 \\ X_1 X_2 \le N}}
    X_1\,|\Omega_{\mathrm{lords}}^{(2)}(X_1, X_2)|.
\end{align}

Inserting Lemma~\ref{lem:two-lords-dyadic} into \eqref{eq:diarchy-dyadic-sum} with $W := \exp\bigl(\frac{4\log N}{\log\log N}\bigr)$, we split the dyadic pairs $(X_1, X_2) \in 2^{\mathbb{Z}_{\ge 0}} \times 2^{\mathbb{Z}_{\ge 0}}$ according to whether $X_1 X_2 > W^3$ or $X_1 X_2 \le W^3$.

If $X_1 X_2 > W^3$, then $X_2^2 \ge X_1 X_2 / (2R) > W^3 / (2R)$, so $X_2 > (2R)^{-1/2} W^{3/2}$, and summing over all $O((\log N)^2)$ such dyadic pairs gives
\begin{align*}
    \frac{1}{\varphi(N)}
    \sum_{\substack{X_1, X_2 \in 2^{\mathbb{Z}_{\ge 0}} \\ H/2 \le X_1 \le N \\ X_1/(2R) \le X_2 \le X_1 \\ W^3 < X_1 X_2 \le N}}
    X_1\,|\Omega_{\mathrm{lords}}^{(2)}(X_1, X_2)|
    &\ll
    R^{1/2} W^{-1/2} (\log N)^4 \log\log N \\
    &\ll
    \frac{(\log N)^7 \log\log N}{H}.
\end{align*}

If $X_1 X_2 \le W^3$, summing geometrically over $X_2 \in 2^{\mathbb{Z}_{\ge 0}}$ with $X_2 \ge X_1/(2R)$ and then over $X_1 \in 2^{\mathbb{Z}_{\ge 0}}$ with $X_1 \ge H/2$ gives
\begin{align*}
    \frac{1}{\varphi(N)}
    \sum_{\substack{X_1, X_2 \in 2^{\mathbb{Z}_{\ge 0}} \\ H/2 \le X_1 \le N \\ X_1/(2R) \le X_2 \le X_1 \\ X_1 X_2 \le W^3}}
    X_1\,|\Omega_{\mathrm{lords}}^{(2)}(X_1, X_2)|
    &\ll
    \frac{N}{\varphi(N)} (\log N)^5
    \sum_{\substack{X_1 \in 2^{\mathbb{Z}_{\ge 0}} \\ X_1 \ge H/2}}
    \sum_{\substack{X_2 \in 2^{\mathbb{Z}_{\ge 0}} \\ X_2 \ge X_1/(2R)}}
    \frac{1}{X_2} \\
    &\ll
    \frac{R (\log N)^5 \log\log N}{H}
    \ll 1.
\end{align*}
Combining the two ranges (and recalling $H = (\log N)^{2026}$) completes the proof.
\end{proof}

\section{Proof of the main theorem}

For all sufficiently large $N$, with $f(N) = \log N$, $R = (\log N)^2$, and $H = (\log N)^{2026}$ as fixed in Section~\ref{sec:keylemmas}, on $\Omega_{\mathrm{king}}$, \eqref{eq:dedekind for kings} gives
\begin{align*}
    \frac{1}{\varphi(N)}
    \sum_{a \in \Omega_{\mathrm{king}}}
    \left|S_{\mathrm{alt}}\!\left(\frac{a}{N}\right)\right|
    =
    \frac{1}{\varphi(N)}
    \sum_{a \in \Omega_{\mathrm{king}}} S\!\left(\frac{a}{N}\right)
    +
    O(\log N).
\end{align*}
On the complement $\Omega_{\mathrm{plebe}} \cup \Omega_{\mathrm{lords}}$, the trivial bound $|S_{\mathrm{alt}}(a/N)| \le S(a/N)$ together with Lemma~\ref{lem:plebe}, Lemma~\ref{lem:higher-lords}, and Lemma~\ref{lem:diarchies} gives
\begin{align*}
    \frac{1}{\varphi(N)}
    \sum_{a \in \Omega_{\mathrm{plebe}} \cup \Omega_{\mathrm{lords}}} S\!\left(\frac{a}{N}\right)
    \ll
    \log N \log\log N.
\end{align*}
Combining these two estimates with \eqref{eq:Sansumaverage} and using \eqref{eq:hickerson-barkan}, we obtain Theorem~\ref{thm:ourresult}:
\begin{align*}
    \frac{1}{\varphi(N)}
    \sum_{a \in \mathbb{Z}_N^*} \left|D\!\left(\frac{a}{N}\right)\right|
    =
    \frac{1}{2\pi^2} \log^2 N + O(\log N \log\log N).
\end{align*}

% -------------------------------------------------------
% BIBLIOGRAPHY
% -------------------------------------------------------
\bibliographystyle{amsplain}
\bibliography{bibliography}

\end{document}